\documentclass[11pt,a4paper]{article}
\usepackage[utf8]{inputenc}
\usepackage{authblk}
\usepackage[top=25truemm,bottom=25truemm,left=25truemm,right=25truemm,footskip=10truemm]{geometry}
\usepackage{booktabs}
\usepackage{amsmath}
\usepackage{amsthm}
\usepackage{float}
\usepackage{amssymb}
\usepackage{amsfonts}
\usepackage{scalefnt}
\usepackage{indentfirst}
\usepackage{setspace}
\usepackage{color}
\usepackage[pdftex]{graphicx}
\usepackage{subcaption}
\usepackage{natbib}
\usepackage{multibib}
\newcites{supp}{References}
\usepackage{url}
\usepackage{placeins}
\usepackage{multirow}
\usepackage{pgfplots}
\pgfplotsset{compat=1.18}

\theoremstyle{plain}
\newtheorem{theorem}{Theorem}
\newtheorem{proposition}{Proposition}
\newtheorem{lemma}{Lemma}
\newtheorem{corollary}{Corollary}

\title{
The cost of interim balance in accidental bias
}

\author[1,*]{Yui Tomo}
\author[1]{Shu Tamano}
\affil[1]{Department of Epidemiology, National Institute of Infectious Diseases, Japan Institute for Health Security, 1-23-1 Toyama, Shinjuku-ku, Tokyo 162-0052, Japan}
\affil[*]{E-mail: tomo.y@jihs.go.jp}
\date{}

\begin{document}

\maketitle

\begin{abstract}
In randomized trials, restricted randomization procedures are used to balance group sizes throughout enrolment.
Accidental bias is the bias that a nuisance factor causes in comparing two treatment groups, and the maximum vulnerability of a randomization design to accidental bias is defined as the largest eigenvalue of the covariance matrix of the assignment vector.
In this study, we show that this vulnerability is an unavoidable cost of interim balance by proving tight lower bounds on it.
\end{abstract}

\noindent
\textbf{Keywords:} Largest eigenvalue, Permuted block randomization, Restricted randomization, Sequential treatment allocation, Vulnerability to accidental bias

\section{Introduction}\label{sec:intro}

In randomized trials, accidental bias is the bias that nuisance factors, such as time trends, cause in comparing two treatment groups.
\citet{Efron1971} assessed the vulnerability of a randomization design to accidental bias by the largest eigenvalue of the covariance matrix of the assignment vector, and referred to this eigenvalue as the maximum vulnerability to accidental bias.
This eigenvalue equals one under complete randomization.

Balancing group sizes is known to increase the maximum vulnerability to accidental bias.
For example, the random allocation design assigns a randomly chosen half of the $n$ subjects to one treatment and the other half to the other treatment.
\citet{SoaresWu1985} showed that the maximum vulnerability of this design is $1 + 1/(n - 1)$, and that this value is the smallest among the randomization designs that force equal group sizes at the end of the trial.
In practice, procedures that balance the numbers of subjects in the treatment groups during enrolment are commonly used.
These procedures include permuted block randomization, the biased coin design, and the big stick design \citep{Efron1971, SoaresWu1983}.
This interim balance can further increase the maximum vulnerability to accidental bias.
Although the maximum vulnerability to accidental bias has been evaluated for specific randomization designs \citep{Efron1971, Steele1980, SoaresWu1983, MarkaryanRosenberger2010, KriegerAzrielKapelner2019}, it has not been investigated how much this vulnerability is unavoidably increased by promoting interim balance, regardless of what randomization design is used.

In this study, we establish lower bounds on the maximum vulnerability to accidental bias that hold for every randomization design under interim balance.
We also prove that these lower bounds are tight, exactly or up to a constant factor.

\section{Preliminaries}\label{sec:setting}

\subsection{Accidental bias}\label{sec:bias}

We consider a trial with $n$ subjects, indexed by their order of enrolment, and two treatments.
Let $z = (z_1, \ldots, z_n)^\top \in \{-1, 1\}^n$ denote the assignment vector, where $z_i = 1$ if subject $i$ receives the experimental treatment and $z_i = -1$ otherwise.
We formalize a randomization design as the distribution of $z$ that it generates.
In this study, for every randomization design, we assume that $\mathbb{P}(z_i = 1) = 1/2$ for every $i$.
Let $M = \mathbb{E}[z z^\top] \in \mathbb{R}^{n \times n}$ denote the second-moment matrix of $z$, and let $\lambda_{\max}(M)$ denote its largest eigenvalue.
We model the response $y_i$ of subject $i \in \{1, \ldots, n\}$ as
\begin{align*}
    y_i
    &=
    x_i + z_i \Delta/2 + \varepsilon_i
    ,
\end{align*}
where $\Delta \in \mathbb{R}$ represents the treatment effect, $x = (x_1, \ldots, x_n)^\top \in \mathbb{R}^n$ is a fixed vector of the values of a nuisance factor, and $\varepsilon = (\varepsilon_1, \ldots, \varepsilon_n)^\top$ is a random vector independent of $z$ with $\mathbb{E}[\varepsilon] = 0$ and $\mathbb{E}[\varepsilon \varepsilon^\top] = \sigma^2 I$.
The estimand is $\Delta$.

We consider the Horvitz--Thompson estimator $\hat{\Delta} = 2n^{-1} \sum_{i=1}^{n} z_i y_i$.
Then, since $z_i^2 = 1$, the bias of $\hat{\Delta}$ given the assignment vector $z$ is given by
\begin{align}
    b_x(z)
    &=
    \mathbb{E}\bigl[ \hat{\Delta} \mid z \bigr] - \Delta
    =
    \frac{2}{n} x^\top z
    .
    \label{eq:bias}
\end{align}
We call $b_x(z)$ the accidental bias for the nuisance factor $x$.
Its square $b_x(z)^2$ is proportional to $(x^\top z)^2$, as in the formulation of accidental bias in \citet{Efron1971}.
Note that $\hat{\Delta}$ coincides with the difference between the mean responses of the two groups when each group has $n/2$ subjects.
We consider the estimator because, even when the group sizes differ, we can express the bias in the same form as the expression \eqref{eq:bias}.

Since $\mathbb{E}[z] = 0$, we have $\mathbb{E}[b_x(z)] = 0$, and the mean squared accidental bias is given by $\mathbb{E}[b_x(z)^2] = 4n^{-2} x^\top M x$.
Since the conditional variance of $\hat{\Delta}$ given $z$ is $4\sigma^2/n$, we have $\mathbb{E}[(\hat{\Delta} - \Delta)^2] = \mathbb{E}[b_x(z)^2] + 4\sigma^2/n$, so that the randomization design affects the mean squared error of $\hat{\Delta}$ only through the mean squared accidental bias $\mathbb{E}[b_x(z)^2]$.

Since the largest eigenvalue of a symmetric matrix is the maximum of its Rayleigh quotient, we have
\begin{align*}
    \max_{x \in \mathbb{R}^n \setminus \{0\}} \frac{\mathbb{E}[b_x(z)^2]}{4\|x\|^2/n^2}
    &=
    \max_{x \in \mathbb{R}^n \setminus \{0\}} \frac{x^\top M x}{\|x\|^2}
    =
    \lambda_{\max}(M)
    .
\end{align*}
The denominator $4\|x\|^2/n^2$ is the value of $\mathbb{E}[b_x(z)^2]$ under complete randomization, for which we have $M = I$.
Thus, $\lambda_{\max}(M)$ can be interpreted as the mean squared accidental bias for the least favourable nuisance factor relative to its value under complete randomization.
Following \citet{Efron1971}, we call $\lambda_{\max}(M)$ the maximum vulnerability to accidental bias.
Since $z_i^2 = 1$, we have $\operatorname{tr}(M) = n$ and hence $\lambda_{\max}(M) \geq 1$.
The equality holds under complete randomization.

\subsection{Interim imbalance}\label{sec:imbalance}

For $t \in \{1, \ldots, n\}$, let $D_t = \sum_{i=1}^{t} z_i$ denote the difference between the group sizes after $t$ subjects.
We call $D_t$ the interim imbalance after $t$ subjects.
Consider a nuisance factor that changes in a step after subject $t$, for example, through a change in the characteristics of the enrolled subjects.
We represent this nuisance factor by the vector $x \in \mathbb{R}^n$ whose first $t$ entries are one and whose other entries are zero.
By the definition \eqref{eq:bias}, we have $b_x(z) = 2D_t/n$.
Thus, the mean squared accidental bias is given by $4\mathbb{E}[D_t^2]/n^2$.

We call $n^{-1} \sum_{t=1}^{n} \mathbb{E}[D_t^2]$ the average interim imbalance.
Under complete randomization, we have $\mathbb{E}[D_t^2] = \sum_{i=1}^{t} \mathbb{E}[z_i^2] = t$, and the average interim imbalance is given by $(n + 1)/2$.

\section{Main results}

\subsection{Lower bounds for every randomization design}\label{sec:main}

Let $U \in \mathbb{R}^{n \times n}$ denote the lower triangular matrix whose entries on and below the diagonal are one, so that $(D_1, \ldots, D_n)^\top = U z$.
We first give the eigenvalues and eigenvectors of $U^\top U$.
For $k \in \{1, \ldots, n\}$, let
\begin{align*}
    \theta_k
    &=
    \frac{(2k - 1)\pi}{2n + 1},
    \qquad
    \ell_k
    =
    \frac{1}{4 \sin^2(\theta_k / 2)}
    .
\end{align*}
Note that $\ell_1 > \cdots > \ell_n$.
By equations~(20) and (21) of \citet{FortianaCuadras1997}, the matrix with $(i, j)$th entry $\min\{i, j\}$ has the eigenvalue $1/\{2(1 - \cos\theta_k)\} = \ell_k$ with an eigenvector whose $t$th entry is $\sin(t\theta_k)$ for each $k \in \{1, \ldots, n\}$.
Since the $(i, j)$th entry of $U^\top U$ is $n + 1 - \max\{i, j\}$, the matrix $U^\top U$ is obtained from this matrix by reversing the order of its rows and columns.
Hence, since $\sin\{(n + 1 - t)\theta_k\} = (-1)^{k-1} \cos\{(t - 1/2)\theta_k\}$, we have the spectral decomposition $U^\top U = \sum_{k=1}^{n} \ell_k v_k v_k^\top$, where $v_1, \ldots, v_n \in \mathbb{R}^n$ are orthonormal and the $t$th entry of $v_k$ is $2(2n + 1)^{-1/2} \cos\{(t - 1/2)\theta_k\}$.
For $k \in \{1, \ldots, n\}$, let $a_k = v_k^\top M v_k = \mathbb{E}[(v_k^\top z)^2]$.
Then, we have
\begin{align}
    \sum_{t=1}^{n} \mathbb{E}\bigl[ D_t^2 \bigr]
    &=
    \operatorname{tr}\bigl( U^\top U M \bigr)
    =
    \sum_{k=1}^{n} \ell_k a_k
    .
    \label{eq:decomp}
\end{align}
Since $\lambda_{\max}(M)$ is the largest eigenvalue of $M$ and $\|v_k\| = 1$, we have $0 \leq a_k \leq \lambda_{\max}(M)$.
Since $v_1, \ldots, v_n$ form an orthonormal basis, we have $\sum_{k=1}^{n} a_k = \operatorname{tr}(M) = n$.
For $n \in \mathbb{N}$ and $\gamma \geq 1$, let
\begin{align}
    h_n(\gamma)
    &=
    \min_{(c_1, \ldots, c_n)^\top \in [0, \gamma]^n} \Bigl\{ \sum_{k=1}^{n} c_k \ell_k : \sum_{k=1}^{n} c_k = n \Bigr\}
    .
    \label{eq:hn}
\end{align}
Then, we have the following theorem.

\begin{theorem}\label{thm:main}
For every distribution of $z$, we have
\begin{align*}
    \sum_{t=1}^{n} \mathbb{E}\bigl[ D_t^2 \bigr]
    &\geq
    h_n\bigl( \lambda_{\max}(M) \bigr)
    .
\end{align*}
\end{theorem}

\begin{proof}
Set $\gamma = \lambda_{\max}(M)$.
Since $\lambda_{\max}(M) \geq 1$ and $(a_1, \ldots, a_n)^\top \in [0, \gamma]^n$ is feasible in the minimization problem \eqref{eq:hn}, from the decomposition \eqref{eq:decomp}, we obtain $\sum_{t=1}^{n} \mathbb{E}[D_t^2] = \sum_{k=1}^{n} \ell_k a_k \geq h_n(\lambda_{\max}(M))$.
\end{proof}

Based on Theorem~\ref{thm:main}, we give a lower bound on $\lambda_{\max}(M)$.
For $\beta > 0$, let $\gamma_n^*(\beta) = \inf\{ \gamma \geq 1 : h_n(\gamma) \leq n \beta \}$.
Then, we have the following corollary.

\begin{corollary}\label{cor:finite}
For every distribution of $z$ with $n^{-1} \sum_{t=1}^{n} \mathbb{E}[D_t^2] \leq \beta$, we have $\lambda_{\max}(M) \geq \gamma_n^*(\beta)$.
\end{corollary}

\begin{proof}
By Theorem~\ref{thm:main}, we have $h_n(\lambda_{\max}(M)) \leq n\beta$.
Since $\lambda_{\max}(M) \geq 1$, from the definition of $\gamma_n^*(\beta)$, we obtain $\lambda_{\max}(M) \geq \gamma_n^*(\beta)$.
\end{proof}

Since $\gamma_n^*(\beta)$ is nonincreasing in $\beta$, Corollary~\ref{cor:finite} implies that the maximum vulnerability to accidental bias has to be large if the interim imbalances are small.
This can be interpreted as follows.
The vector $v_k$ is a cosine wave with frequency $\theta_k$, and $a_k$ is the variance of $z$ at this frequency.
By the decomposition \eqref{eq:decomp}, this variance contributes to $\sum_{t=1}^{n} \mathbb{E}[D_t^2]$ with the weight $\ell_k$, and the weight is large at low frequencies.
Since the total variance $\sum_{k=1}^{n} a_k = n$ is the same for every randomization design, the variance has to be concentrated at high frequencies for the interim imbalances to be small.
Indeed, \citet{Efron1971} computed the spectral density of the assignments for the stationary biased coin design and found that the variance is small at low frequencies and large at high frequencies.
Since $a_k \leq \lambda_{\max}(M)$, this concentration requires a large maximum vulnerability to accidental bias.

We next give a lower bound on $\lambda_{\max}(M)$ that is explicit in $\beta$.
Since $D_t$ is odd for odd $t$, we have $D_t^2 \geq 1$ for odd $t$.
Hence, for every randomization design, it holds that $n^{-1} \sum_{t=1}^{n} \mathbb{E}[D_t^2] \geq 1/2$.
Then, we have the following corollary.

\begin{corollary}\label{cor:lambda}
Suppose that $n^{-1} \sum_{t=1}^{n} \mathbb{E}[D_t^2] \leq \beta$ for every $n \in \mathbb{N}$.
Then, we have
\begin{align}
    \liminf_{n \to \infty} \lambda_{\max}(M_n)
    &\geq
    1 + \frac{1}{\pi^2 \beta - 2}
    ,
    \label{eq:asymp}
\end{align}
where we write $M = M_n$ to indicate the dependence on $n$.
\end{corollary}

\begin{proof}
Let $n \in \mathbb{N}$ and $\gamma = \lambda_{\max}(M_n)\{1 + 1/(2n)\}$.
Since $\lambda_{\max}(M_n) \geq 1$, we have $\gamma > 1$.
By Theorem~\ref{thm:main} and Lemmas~\ref{lem:riemann} and \ref{lem:hbound} of the Supplementary Material, we obtain $\beta \geq n^{-1} h_n(\lambda_{\max}(M_n)) \geq 2/\pi^2 + 1/\{\pi^2 (\gamma - 1)\}$.
Hence, we have $\pi^2 \beta - 2 \geq 1/(\gamma - 1) > 0$ and $\gamma \geq 1 + 1/(\pi^2 \beta - 2)$, so that
\begin{align*}
    \lambda_{\max}(M_n)
    &\geq
    \frac{1 + 1/(\pi^2 \beta - 2)}{1 + 1/(2n)}
    .
\end{align*}
Since the right-hand side converges to $1 + 1/(\pi^2 \beta - 2)$ as $n \to \infty$, we have the inequality \eqref{eq:asymp}.
\end{proof}

Corollary~\ref{cor:lambda} implies that the maximum vulnerability to accidental bias does not converge to one as $n \to \infty$ if the average interim imbalance is bounded.
In contrast, under the random allocation design, the maximum vulnerability is $1 + 1/(n - 1)$ and converges to one.
Since $n^{-1} \sum_{t=1}^{n} \mathbb{E}[D_t^2] \leq \max_{t} \mathbb{E}[D_t^2]$, Corollary~\ref{cor:lambda} also holds with $\beta$ replaced by an upper bound on $\max_{t} \mathbb{E}[D_t^2]$.
For example, for a randomization design forcing $|D_t| \leq K$ for every $t$, we have $\max_{t} \mathbb{E}[D_t^2] \leq K^2$.

Theorem~\ref{thm:main} uses only the trace and the largest eigenvalue of $M$.
By using the parity of $D_t$, we obtain a sharper lower bound for even $n$ when the average interim imbalance is small.
Then, we have the following theorem.

\begin{theorem}\label{thm:parity}
Suppose that $n$ is even.
Then, for every distribution of $z$, we have
\begin{align*}
    \lambda_{\max}(M)
    &\geq
    3 - \frac{2}{n} \sum_{t=1}^{n} \mathbb{E}\bigl[ D_t^2 \bigr]
    .
\end{align*}
\end{theorem}

\begin{proof}
Let $m = n/2$ and $D_0 = 0$.
For $k \in \{1, \ldots, m\}$, let $w_k = 2^{-1/2}(e_{2k-1} - e_{2k})$, where $e_i \in \mathbb{R}^n$ is the $i$th standard basis vector.
Since $z_i^2 = 1$, we have $(z_{2k-1} - z_{2k})^2 = 4 - (z_{2k-1} + z_{2k})^2 = 4 - (D_{2k} - D_{2k-2})^2$, and hence
\begin{align*}
    w_k^\top M w_k
    &=
    \frac{1}{2} \mathbb{E}\bigl[ (z_{2k-1} - z_{2k})^2 \bigr]
    =
    2 - \frac{1}{2} \mathbb{E}\bigl[ (D_{2k} - D_{2k-2})^2 \bigr]
    .
\end{align*}
Since $D_{2k-2}$ and $D_{2k}$ are even and $|D_{2k} - D_{2k-2}| \leq 2$, we have $D_{2k-2} D_{2k} \geq 0$, and hence $(D_{2k} - D_{2k-2})^2 \leq D_{2k}^2 + D_{2k-2}^2$.
Since $\lambda_{\max}(M)$ is the largest eigenvalue of $M$ and $\|w_k\| = 1$, we obtain
\begin{align*}
    \lambda_{\max}(M)
    &\geq
    \frac{1}{m} \sum_{k=1}^{m} w_k^\top M w_k
    \geq
    2 - \frac{1}{2m} \sum_{k=1}^{m} \mathbb{E}\bigl[ D_{2k}^2 + D_{2k-2}^2 \bigr]
    \geq
    2 - \frac{1}{m} \sum_{k=1}^{m} \mathbb{E}\bigl[ D_{2k}^2 \bigr]
    \\
    &\geq
    3 - \frac{1}{m} \sum_{t=1}^{n} \mathbb{E}\bigl[ D_t^2 \bigr]
    .
\end{align*}
Here, the last inequality holds because $\sum_{k=1}^{m} \mathbb{E}[D_{2k}^2] + m \leq \sum_{k=1}^{m} \mathbb{E}[D_{2k}^2] + \sum_{k=1}^{m} \mathbb{E}[D_{2k-1}^2] = \sum_{t=1}^{n} \mathbb{E}[D_t^2]$, since $D_{2k-1}^2 \geq 1$ for $k \in \{1, \ldots, m\}$.
\end{proof}

As a numerical example, when $n = 100$ and the average interim imbalance is $1/2$, the lower bound of Theorem~\ref{thm:parity} is $2$, and the lower bound of Corollary~\ref{cor:finite} is $\gamma_{100}^*(1/2) = 1.352$.
Hence, the former is indeed sharper than the latter in this case.

\subsection{Tightness and attainability}\label{sec:pb}

We next investigate the tightness of the derived lower bounds.
For this purpose, we consider permuted block randomization, since its maximum vulnerability and average interim imbalance have explicit forms.
In permuted block randomization with an even block size $L$, the subjects are divided into consecutive blocks of size $L$, and the assignments in each block are independent of the other blocks.
In each block, a randomly chosen half of the $L$ subjects is assigned to one treatment and the other half to the other treatment.
Let $\beta_L$ denote the average interim imbalance in this setting.
Then, we have the following proposition.

\begin{proposition}\label{prop:pb}
Suppose that $L \geq 2$ is even and that $n$ is a multiple of $L$.
Then, for permuted block randomization with block size $L$, we have
\begin{align}
    1 + \frac{1}{\pi^2 \beta_L - 2}
    &\leq
    \lambda_{\max}(M)
    \leq
    1 + \frac{\pi^2/2 - 2}{\pi^2 \beta_L - 2}
    .
    \label{eq:pb}
\end{align}
\end{proposition}

\begin{proof}
As shown in \citet{Efron1971}, we have $\mathbb{E}[z_i z_j] = -1/(L - 1)$ for distinct subjects $i$ and $j$ in the same block and $\lambda_{\max}(M) = L/(L - 1)$ in this setting.
If subject $t$ is the $s$th subject in a block, then $D_t$ is the sum of the first $s$ assignments in this block.
Thus, we have
\begin{align*}
    \mathbb{E}\bigl[ D_t^2 \bigr]
    &=
    \sum_{i=t-s+1}^{t} \mathbb{E}\bigl[ z_i^2 \bigr]
    +
    \sum_{t-s+1 \leq i \neq j \leq t} \mathbb{E}[z_i z_j]
    =
    s - \frac{s(s - 1)}{L - 1}
    =
    \frac{s(L - s)}{L - 1}
    .
\end{align*}
Hence, we have $\beta_L = L^{-1} \sum_{s=1}^{L} s(L - s)/(L - 1) = (L + 1)/6$.
Since $L - 1 = 6\beta_L - 2$, we have $\lambda_{\max}(M) = 1 + 1/(6\beta_L - 2)$.
Since $\pi^2/3 - 2 > 0$ and $6\beta_L - 2 = L - 1 \geq 1$, we have
\begin{align*}
    1
    &\leq
    \frac{\pi^2}{6}
    \leq
    \frac{\pi^2 \beta_L - 2}{6\beta_L - 2}
    =
    \frac{\pi^2}{6} + \frac{\pi^2/3 - 2}{6\beta_L - 2}
    \leq
    \frac{\pi^2}{2} - 2
    .
\end{align*}
By dividing each side by $\pi^2 \beta_L - 2 > 0$, we obtain the statement.
\end{proof}

The left-hand side of the inequality \eqref{eq:pb} is equal to the lower bound \eqref{eq:asymp} with $\beta = \beta_L$.
Thus, the lower bound \eqref{eq:asymp} on $\lambda_{\max}(M) - 1$ is tight up to the constant factor $\pi^2/2 - 2 \approx 2.93$.

Regarding the attainability of the lower bound of Theorem~\ref{thm:parity}, we have the following proposition.

\begin{proposition}\label{prop:exact}
Suppose that $n$ is a multiple of 4, and let $1/2 \leq \beta \leq 5/6$.
Then, the minimum of $\lambda_{\max}(M)$ over all distributions of $z$ with $n^{-1} \sum_{t=1}^{n} \mathbb{E}[D_t^2] \leq \beta$ is $3 - 2\beta$.
\end{proposition}

See Section~\ref{sec:S3} of the Supplementary Material for the proof.
Proposition~\ref{prop:exact} implies that, when $n$ is a multiple of 4, for every $\beta$ between $1/2$ and $5/6$, there exists a randomization design with $n^{-1} \sum_{t=1}^{n} \mathbb{E}[D_t^2] = \beta$ that attains the lower bound of Theorem~\ref{thm:parity}.
In particular, permuted block randomization attains this lower bound with $(\beta_L, \lambda_{\max}(M)) = (1/2, 2)$ for $L = 2$ and $(5/6, 4/3)$ for $L = 4$.

\section{Illustration}\label{sec:sim}

\begin{figure}[t]
\centering
\begin{tikzpicture}
\begin{axis}[
    width=9cm, height=6.5cm,
    xmode=log, log basis x=10,
    xmin=0.42, xmax=32, ymin=0.95, ymax=2.15,
    xtick={0.5,1,2,5,10,20},
    xticklabels={0.5,1,2,5,10,20},
    minor xtick={},
    ytick={1,1.2,1.4,1.6,1.8,2},
    yticklabel style={/pgf/number format/fixed, /pgf/number format/precision=1, /pgf/number format/fixed zerofill},
    axis x line*=bottom, axis y line*=left, tick align=outside,
    tick label style={font=\footnotesize},
    label style={font=\small},
    xlabel={Average interim imbalance, $\beta$},
    ylabel={Maximum vulnerability, $\lambda_{\max}(M)$},
    legend style={draw=none, fill=none, font=\footnotesize, at={(0.98,0.98)}, anchor=north east, cells={anchor=west}},
]
\addplot[black, dashed, thick] coordinates {(0.5000,1.3520) (0.5263,1.3226) (0.5539,1.2963) (0.5830,1.2731) (0.6136,1.2522) (0.6458,1.2334) (0.6797,1.2166) (0.7154,1.2014) (0.7530,1.1874) (0.7925,1.1747) (0.8341,1.1629) (0.8779,1.1524) (0.9240,1.1427) (0.9726,1.1336) (1.0236,1.1251) (1.0774,1.1176) (1.1340,1.1102) (1.1935,1.1038) (1.2562,1.0974) (1.3222,1.0918) (1.3916,1.0862) (1.4647,1.0815) (1.5416,1.0766) (1.6225,1.0724) (1.7077,1.0684) (1.7974,1.0641) (1.8918,1.0609) (1.9911,1.0576) (2.0957,1.0542) (2.2057,1.0512) (2.3215,1.0487) (2.4435,1.0461) (2.5718,1.0433) (2.7068,1.0409) (2.8489,1.0391) (2.9985,1.0371) (3.1560,1.0351) (3.3217,1.0330) (3.4962,1.0308) (3.6798,1.0297) (3.8730,1.0284) (4.0764,1.0271) (4.2904,1.0257) (4.5157,1.0243) (4.7528,1.0228) (5.0024,1.0211) (5.2651,1.0201) (5.5416,1.0194) (5.8326,1.0188) (6.1389,1.0181) (6.4612,1.0174) (6.8005,1.0166) (7.1576,1.0158) (7.5335,1.0149) (7.9291,1.0140) (8.3454,1.0131) (8.7837,1.0121) (9.2449,1.0110) (9.7304,1.0101) (10.2413,1.0100) (10.7791,1.0098) (11.3452,1.0097) (11.9409,1.0095) (12.5679,1.0094) (13.2279,1.0092) (13.9225,1.0090) (14.6536,1.0089) (15.4231,1.0087) (16.2330,1.0085) (17.0854,1.0083) (17.9826,1.0080) (18.9269,1.0078) (19.9208,1.0076) (20.9668,1.0073) (22.0678,1.0070) (23.2267,1.0067) (24.4463,1.0064) (25.7300,1.0061) (27.0812,1.0058) (28.5032,1.0054) (30.0000,1.0051)};
\addlegendentry{Lower bound $\gamma_{100}^*(\beta)$}
\addplot[black, thick] coordinates {(0.5000,2.0000) (0.5167,1.9667) (0.5333,1.9333) (0.5500,1.9000) (0.5667,1.8667) (0.5833,1.8333) (0.6000,1.8000) (0.6167,1.7667) (0.6333,1.7333) (0.6500,1.7000) (0.6667,1.6667) (0.6833,1.6333) (0.7000,1.6000) (0.7167,1.5667) (0.7333,1.5333) (0.7500,1.5000) (0.7667,1.4667) (0.7833,1.4333) (0.8000,1.4000) (0.8167,1.3667) (0.8333,1.3333)};
\addlegendentry{Minimum $3 - 2\beta$}
\addplot[only marks, mark=*, mark size=1.8pt, black] coordinates {(0.5000,2.0000) (0.8333,1.3333) (1.8333,1.1111) (3.5000,1.0526) (8.5000,1.0204) (16.8333,1.0101)};
\addlegendentry{Permuted blocks}
\node[anchor=south west, font=\scriptsize, inner sep=1.5pt] at (axis cs:0.5000,2.0000) {$L = 2$};
\node[anchor=south west, font=\scriptsize, inner sep=1.5pt] at (axis cs:0.8333,1.3333) {$L = 4$};
\node[anchor=south west, font=\scriptsize, inner sep=1.5pt] at (axis cs:1.8333,1.1111) {$L = 10$};
\node[anchor=south west, font=\scriptsize, inner sep=1.5pt] at (axis cs:3.5000,1.0526) {$L = 20$};
\node[anchor=south west, font=\scriptsize, inner sep=1.5pt] at (axis cs:8.5000,1.0204) {$L = 50$};
\node[anchor=south west, font=\scriptsize, inner sep=1.5pt] at (axis cs:16.8333,1.0101) {$L = 100$};
\end{axis}
\end{tikzpicture}
\caption{Maximum vulnerability to accidental bias $\lambda_{\max}(M)$ against the average interim imbalance $\beta$ for permuted block randomization with block size $L$ ($n = 100$). The dashed curve is the lower bound $\gamma_{100}^*(\beta)$ of Corollary~\ref{cor:finite}, and the solid line is the minimum $3 - 2\beta$ of Proposition~\ref{prop:exact}.}
\label{fig:sim}
\end{figure}
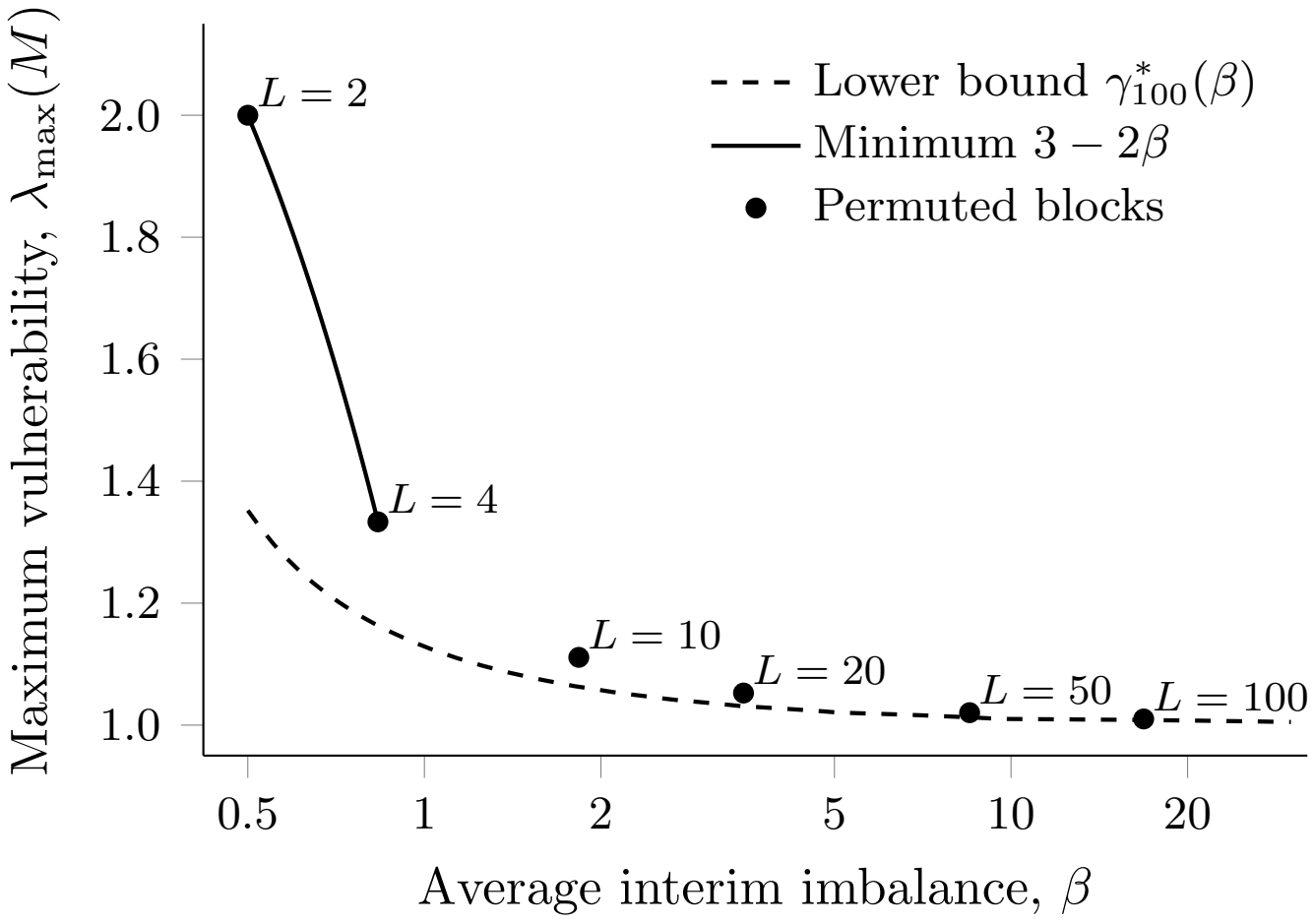

For $n = 100$, we computed $\lambda_{\max}(M)$ and the average interim imbalance $\beta_L$ of permuted block randomization with $L \in \{2, 4, 10, 20, 50, 100\}$.
We also computed the lower bound $\gamma_{100}^*(\beta)$ of Corollary~\ref{cor:finite} by bisection on $\gamma$ with the explicit form of $h_n$ provided in Section~\ref{sec:S1} of the Supplementary Material, and the minimum $3 - 2\beta$ of Proposition~\ref{prop:exact}.
Figure~\ref{fig:sim} shows the results.
For $L = 2$ and $L = 4$, $\lambda_{\max}(M)$ was equal to the minimum $3 - 2\beta_L$.
As $L$ became large, $\lambda_{\max}(M)$ approached $\gamma_{100}^*(\beta_L)$.
The code for the illustration is available at \url{https://github.com/t-yui/accidental-bias-interim-balance}.

\section*{Declaration of the use of generative AI and AI-assisted technologies}

During the preparation of this work the authors used Claude Opus 5.5 in order to assist with drafting the rough proofs for mathematical arguments, the rough copy of the manuscript, and the code for the numerical illustration.
The authors used ChatGPT 6.2 Astra in order to obtain the suggestion of Theorem~\ref{thm:parity} and Proposition~\ref{prop:exact} together with their rough proofs.
The authors used Claude Opus 5.6 for proofreading and English language editing.
After using these tools the authors thoroughly verified and polished the proofs, reviewed and revised the manuscript, and take full responsibility for the content of the publication.

\section*{Supplementary material}

The Supplementary Material includes the explicit form of $h_n$, the lower bound on $h_n$, and the proof of Proposition~\ref{prop:exact}.

\bibliographystyle{apalike}
\bibliography{bibliography}

\clearpage
\setcounter{page}{1}
\setcounter{section}{0}
\setcounter{equation}{0}
\setcounter{table}{0}
\setcounter{figure}{0}
\setcounter{theorem}{0}
\setcounter{lemma}{0}
\counterwithout{equation}{section}
\renewcommand{\thesection}{S\arabic{section}}
\renewcommand{\theequation}{S\arabic{equation}}
\renewcommand{\thetable}{S\arabic{table}}
\renewcommand{\thefigure}{S\arabic{figure}}
\renewcommand{\thetheorem}{S\arabic{theorem}}
\renewcommand{\thelemma}{S\arabic{lemma}}

\begin{center}
    \textbf{\Large Supplementary Material for ``The cost of interim balance in accidental bias''}
\end{center}

\section{Explicit form of $h_n$}\label{sec:S1}

Recall that, for $k \in \{1, \ldots, n\}$, we have
\begin{align*}
    \theta_k
    &=
    \frac{(2k - 1)\pi}{2n + 1},
    \qquad
    \ell_k
    =
    \frac{1}{4 \sin^2(\theta_k / 2)}
    ,
\end{align*}
and that $\ell_1 > \cdots > \ell_n$.
For $n \in \mathbb{N}$ and $\gamma \geq 1$, the function $h_n$ is defined by
\begin{align}
    h_n(\gamma)
    &=
    \min_{(c_1, \ldots, c_n)^\top \in [0, \gamma]^n} \Bigl\{ \sum_{k=1}^{n} c_k \ell_k : \sum_{k=1}^{n} c_k = n \Bigr\}
    .
    \label{eq:S-hn-def}
\end{align}
We give the explicit form of $h_n$ as follows.

\begin{lemma}\label{lem:hn}
For every $\gamma \geq 1$, we have
\begin{align*}
    h_n(\gamma)
    &=
    \sum_{k=1}^{n} \min\bigl\{ \gamma, \max\{0, n - (n - k)\gamma\} \bigr\} \ell_k
    .
\end{align*}
\end{lemma}

\begin{proof}
For $k \in \{1, \ldots, n\}$, let $c^\star_k = \min\{\gamma, \max\{0, n - (n - k)\gamma\}\}$.
Then, we have $0 \leq c^\star_k \leq \gamma$ and
\begin{align*}
    c^\star_k
    &=
    \begin{cases}
        \gamma & \text{if } (n - k + 1)\gamma \leq n, \\
        n - (n - k)\gamma & \text{if } (n - k)\gamma \leq n < (n - k + 1)\gamma, \\
        0 & \text{if } n < (n - k)\gamma.
    \end{cases}
\end{align*}
In each case, we have $c^\star_k = \min\{n, (n - k + 1)\gamma\} - \min\{n, (n - k)\gamma\}$.
Therefore, since $\gamma \geq 1$, we obtain
\begin{align*}
    \sum_{k=1}^{n} c^\star_k
    &=
    \min\{n, n\gamma\} - \min\{n, 0\}
    =
    n
    .
\end{align*}
Hence, $c^\star = (c^\star_1, \ldots, c^\star_n)^\top$ is feasible in the minimization problem \eqref{eq:S-hn-def}.

Let $k_0$ be the smallest $k$ with $c^\star_k > 0$.
For $k < k_0$, by the definition of $k_0$, it holds that $c^\star_k = 0$.
For $k > k_0$, by the definition of $c^\star_k$, it holds that $n - (n - k)\gamma = n - (n - k_0)\gamma + (k - k_0)\gamma > (k - k_0)\gamma \geq \gamma$, and hence $c^\star_k = \gamma$.

Let $c = (c_1, \ldots, c_n)^\top$ be feasible in the minimization problem \eqref{eq:S-hn-def}.
For $k < k_0$, we have $c_k - c^\star_k = c_k \geq 0$ and $\ell_k > \ell_{k_0}$.
For $k > k_0$, we have $c_k - c^\star_k = c_k - \gamma \leq 0$ and $\ell_k < \ell_{k_0}$.
Hence, we have $(c_k - c^\star_k)(\ell_k - \ell_{k_0}) \geq 0$ for every $k$.
Since $\sum_{k=1}^{n} (c_k - c^\star_k) = n - n = 0$, we obtain
\begin{align*}
    \sum_{k=1}^{n} c_k \ell_k - \sum_{k=1}^{n} c^\star_k \ell_k
    &=
    \sum_{k=1}^{n} (c_k - c^\star_k) \ell_k
    =
    \sum_{k=1}^{n} (c_k - c^\star_k) \ell_k - \sum_{k=1}^{n} (c_k - c^\star_k) \ell_{k_0}
    \\
    &=
    \sum_{k=1}^{n} (c_k - c^\star_k)(\ell_k - \ell_{k_0})
    \geq
    0
    .
\end{align*}
Since $c^\star$ is feasible and $\sum_{k=1}^{n} c_k \ell_k \geq \sum_{k=1}^{n} c^\star_k \ell_k$ for every feasible $c$, the vector $c^\star$ attains the minimum in the definition \eqref{eq:S-hn-def} of $h_n(\gamma)$.
Hence, we obtain
\begin{align*}
    h_n(\gamma)
    &=
    \sum_{k=1}^{n} c^\star_k \ell_k
    =
    \sum_{k=1}^{n} \min\bigl\{ \gamma, \max\{0, n - (n - k)\gamma\} \bigr\} \ell_k
    .
\end{align*}
\end{proof}

\section{Lower bound on $h_n$}\label{sec:S2}

For $\gamma > 1$, let
\begin{align*}
    h(\gamma)
    &=
    \frac{\gamma}{2\pi} \tan\Bigl( \frac{\pi}{2\gamma} \Bigr)
    .
\end{align*}
Let $f(\theta) = \{4\sin^2(\theta/2)\}^{-1}$ for $\theta \in (0, \pi]$.
Then, we have $\theta_k \in (0, \pi)$ and $\ell_k = f(\theta_k)$ for every $k \in \{1, \ldots, n\}$.

We prove two inequalities used in the proof of Corollary~\ref{cor:lambda}.
The first inequality is as follows.

\begin{lemma}\label{lem:riemann}
For every $n \in \mathbb{N}$ and $\gamma \geq 1$, we have
\begin{align*}
    \frac{1}{n} h_n(\gamma)
    &\geq
    h\Bigl( \gamma \Bigl\{ 1 + \frac{1}{2n} \Bigr\} \Bigr)
    .
\end{align*}
\end{lemma}

\begin{proof}
Let $\delta = 2\pi/(2n + 1)$.
Since $\theta_{k+1} = \theta_k + \delta$ and $\theta_n + \delta = \pi$, we have
\begin{align*}
    \theta_k
    &=
    \pi - (n - k + 1)\delta
    ,
    \quad\text{for}\quad
    k \in \{1, \ldots, n\}
    .
\end{align*}
For $k \in \{1, \ldots, n\}$, let $c^\star_k = \min\{\gamma, \max\{0, n - (n - k)\gamma\}\}$.
Then, by Lemma~\ref{lem:hn}, we have
\begin{align*}
    h_n(\gamma)
    &=
    \sum_{k=1}^{n} c^\star_k f(\theta_k)
    .
\end{align*}

For $k \in \{1, \ldots, n\}$, let $J_k = [\theta_k, \theta_k + \delta] \cap [\pi - n\delta/\gamma, \pi]$.
Since $\theta_k + \delta = \pi - (n - k)\delta \leq \pi$, we obtain
\begin{align*}
    \int_{J_k} d\theta
    &=
    \max\Bigl\{ 0, \min\{ \theta_k + \delta, \pi \} - \max\Bigl\{ \theta_k, \pi - \frac{n\delta}{\gamma} \Bigr\} \Bigr\}
    \\
    &=
    \max\Bigl\{ 0, \pi - (n - k)\delta - \max\Bigl\{ \pi - (n - k + 1)\delta, \pi - \frac{n\delta}{\gamma} \Bigr\} \Bigr\}
    \\
    &=
    \max\Bigl\{ 0, \min\Bigl\{ \delta, \frac{n\delta}{\gamma} - (n - k)\delta \Bigr\} \Bigr\}
    \\
    &=
    \frac{\delta}{\gamma} \max\bigl\{ 0, \min\{ \gamma, n - (n - k)\gamma \} \bigr\}
    \\
    &=
    \frac{\delta}{\gamma} c^\star_k
    .
\end{align*}
Since $J_k \subset [\theta_k, \theta_k + \delta]$ and $f$ is decreasing on $(0, \pi]$, we have
\begin{align}
    c^\star_k f(\theta_k)
    &=
    \frac{\gamma}{\delta} \int_{J_k} f(\theta_k)\,d\theta
    \geq
    \frac{\gamma}{\delta} \int_{J_k} f(\theta)\,d\theta
    .
    \label{eq:integral-ineq}
\end{align}
Since $\theta_k + \delta = \theta_{k+1}$ for $k < n$ and $\theta_n + \delta = \pi$, the intervals $[\theta_1, \theta_1 + \delta], \ldots, [\theta_n, \theta_n + \delta]$ cover $[\theta_1, \pi]$.
Moreover, since $\pi - n\delta/\gamma \geq \pi - n\delta = \theta_1 > 0$, we have
\begin{align}
    \bigcup_{k=1}^{n} J_k
    &=
    [\pi - n\delta/\gamma, \pi]
    .
    \label{eq:union-Jk}
\end{align}
Therefore, we obtain
\begin{align*}
    \frac{1}{n} h_n(\gamma)
    &=
    \frac{1}{n} \sum_{k=1}^{n} c^\star_k f(\theta_k)
    \\
    &\geq
    \frac{\gamma}{n\delta} \sum_{k=1}^{n} \int_{J_k} f(\theta)\,d\theta
    \quad\text{(Because of the inequality~\eqref{eq:integral-ineq}.)}
    \\
    &\geq
    \frac{\gamma}{n\delta} \int_{\pi - n\delta/\gamma}^{\pi} f(\theta)\,d\theta
    \quad\text{(Because of the union~\eqref{eq:union-Jk} of $J_k$ and $f > 0$.)}
    \\
    &=
    \frac{\gamma}{2n\delta} \tan\Bigl( \frac{n\delta}{2\gamma} \Bigr)
    \\
    &=
    \frac{\gamma\{1 + 1/(2n)\}}{2\pi} \tan\Bigl( \frac{\pi}{2\gamma\{1 + 1/(2n)\}} \Bigr)
    \\
    &=
    h\Bigl( \gamma \Bigl\{ 1 + \frac{1}{2n} \Bigr\} \Bigr)
    .
\end{align*}
\end{proof}

The second inequality is as follows.

\begin{lemma}\label{lem:hbound}
For every $\varepsilon > 0$, we have
\begin{align*}
    h(1 + \varepsilon)
    &\geq
    \frac{2}{\pi^2} + \frac{1}{\pi^2 \varepsilon}
    .
\end{align*}
\end{lemma}

\begin{proof}
We first show that
\begin{align}
    \cot x
    &\geq
    \frac{1}{x} - \frac{4x}{\pi^2}
    \label{eq:S-cot}
\end{align}
for $x \in (0, \pi/2]$.
By equation~4.22.3 of \citetsupp{DLMF}, for $x \in (0, \pi)$, we have
\begin{align*}
    \frac{1}{x} - \cot x
    &=
    \sum_{j=1}^{\infty} \frac{2x}{j^2\pi^2 - x^2}
    ,
\end{align*}
and hence the function $g(x) := (1/x - \cot x)/x$ is increasing on $(0, \pi)$.
Since $g(\pi/2) = 4/\pi^2$, we have $g(x) \leq 4/\pi^2$ for $x \in (0, \pi/2]$.
The inequality $g(x) \leq 4/\pi^2$ means \eqref{eq:S-cot}.

Therefore, we obtain the statement as follows.
\begin{align*}
    h(1 + \varepsilon)
    &=
    \frac{1 + \varepsilon}{2\pi} \tan\Bigl( \frac{\pi}{2(1 + \varepsilon)} \Bigr)
    \\
    &=
    \frac{1 + \varepsilon}{2\pi} \tan\Bigl( \frac{\pi}{2} - \frac{\pi\varepsilon}{2(1 + \varepsilon)} \Bigr)
    \\
    &=
    \frac{1 + \varepsilon}{2\pi} \cot\Bigl( \frac{\pi\varepsilon}{2(1 + \varepsilon)} \Bigr)
    \\
    &\geq
    \frac{1 + \varepsilon}{2\pi} \Bigl\{ \frac{2(1 + \varepsilon)}{\pi\varepsilon} - \frac{4}{\pi^2} \cdot \frac{\pi\varepsilon}{2(1 + \varepsilon)} \Bigr\}
    \\
    &\qquad
    \text{(Because of the inequality~\eqref{eq:S-cot}, since $0 < \pi\varepsilon/\{2(1 + \varepsilon)\} < \pi/2$.)}
    \\
    &=
    \frac{1 + \varepsilon}{2\pi} \Bigl\{ \frac{2(1 + \varepsilon)}{\pi\varepsilon} - \frac{2\varepsilon}{\pi(1 + \varepsilon)} \Bigr\}
    \\
    &=
    \frac{(1 + \varepsilon)^2 - \varepsilon^2}{\pi^2 \varepsilon}
    \\
    &=
    \frac{1 + 2\varepsilon}{\pi^2 \varepsilon}
    \\
    &=
    \frac{2}{\pi^2} + \frac{1}{\pi^2 \varepsilon}
    .
\end{align*}
\end{proof}

\section{Proof of Proposition~\ref{prop:exact}}\label{sec:S3}

We prove Proposition~\ref{prop:exact} by using Theorem~\ref{thm:parity}.

\begin{proof}[Proof of Proposition~\ref{prop:exact}]
We first show that $3 - 2\beta$ is a lower bound.
Suppose that a distribution of $z$ satisfies $n^{-1} \sum_{t=1}^{n} \mathbb{E}[D_t^2] \leq \beta$.
By Theorem~\ref{thm:parity}, we have
\begin{align*}
    \lambda_{\max}(M)
    &\geq
    3 - \frac{2}{n} \sum_{t=1}^{n} \mathbb{E}\bigl[ D_t^2 \bigr]
    \\
    &\geq
    3 - 2\beta
    .
\end{align*}

We next show that this lower bound is attained.
Since $n$ is a multiple of 4, permuted block randomization with $L = 2$ and with $L = 4$ is defined.
For $L \in \{2, 4\}$, let $M_L$ and $D_t^{(L)}$ denote $M$ and $D_t$ under permuted block randomization with block size $L$.
Let $q = 3(\beta - 1/2) \in [0, 1]$, and consider the randomization design that uses permuted block randomization with $L = 4$ with probability $q$ and with $L = 2$ with probability $1 - q$, chosen at the start of the trial.
Since the average interim imbalance of permuted block randomization is $\beta_2 = 1/2$ for $L = 2$ and $\beta_4 = 5/6$ for $L = 4$, the average interim imbalance of this design is
\begin{align*}
    \frac{1}{n} \sum_{t=1}^{n} \Bigl\{ (1 - q) \mathbb{E}\bigl[ (D_t^{(2)})^2 \bigr] + q \mathbb{E}\bigl[ (D_t^{(4)})^2 \bigr] \Bigr\}
    &=
    \frac{1 - q}{2} + \frac{5q}{6}
    \\
    &=
    \frac{1}{2} + \frac{q}{3}
    \\
    &=
    \beta
    ,
\end{align*}
and its second-moment matrix is $(1 - q) M_2 + q M_4$.
Since $\lambda_{\max}(M_L) = L/(L - 1)$ for permuted block randomization with block size $L$, we have $\lambda_{\max}(M_2) = 2$ and $\lambda_{\max}(M_4) = 4/3$.
In addition, $\lambda_{\max}(A) = \max_{\|v\| = 1} v^\top A v$ for every symmetric matrix $A$, and hence the function $\lambda_{\max}$ is convex on the set of symmetric matrices.
Therefore, we obtain
\begin{align*}
    \lambda_{\max}\bigl( (1 - q) M_2 + q M_4 \bigr)
    &\leq
    (1 - q) \lambda_{\max}(M_2) + q \lambda_{\max}(M_4)
    \\
    &=
    2(1 - q) + \frac{4q}{3}
    \\
    &=
    2 - \frac{2q}{3}
    \\
    &=
    3 - 2\beta
    .
\end{align*}
Therefore, this design attains the lower bound $3 - 2\beta$, and it is the minimum.
\end{proof}

\bibliographystylesupp{apalike}
\bibliographysupp{bibliography}

\end{document}